\documentclass[12pt]{amsart}
\usepackage{graphicx}
\usepackage{amsmath}
\usepackage{amsthm}
\usepackage{amssymb}
\usepackage{amsfonts}
\usepackage{mathtools}
\usepackage{xcolor}
\usepackage{hyperref}
\usepackage{mathrsfs}
\usepackage{tikz}
\usepackage{xstring}
\usetikzlibrary{calc}
\hypersetup{
	colorlinks,
	citecolor=black,
	filecolor=black,
	linkcolor=black,
	urlcolor=black
}
\usepackage{float}
\usepackage{fullpage}
\usepackage{bbm}
\usepackage{bm}
\usepackage{ytableau}
\usepackage{diagbox}
\usepackage{enumitem}

\ytableausetup{boxsize=2em}

\definecolor{cbSkyBlue}{RGB}{86,180,233}
\definecolor{cbPurple}{RGB}{204,121,167}

\theoremstyle{plain}
\newtheorem{theorem}{Theorem}[section]
\newtheorem{proposition}[theorem]{Proposition}

\newtheorem{corollary}[theorem]{Corollary}
\newtheorem{lemma}[theorem]{Lemma}

\theoremstyle{definition}
\newtheorem{definition}[theorem]{Definition}
\newtheorem{example}[theorem]{Example}
\newtheorem{remark}[theorem]{Remark}

\DeclareMathOperator{\SYT}{SYT}
\DeclareMathOperator{\ST}{ST}

\DeclareMathOperator{\shape}{shape}
\DeclareMathOperator{\Des}{Des}
\DeclareMathOperator{\des}{des}
\DeclareMathOperator{\Codes}{{Codes}}
\DeclareMathOperator{\codes}{{codes}}
\DeclareMathOperator{\comaj}{{comaj}}

\DeclareMathOperator{\maj}{maj}

\DeclareMathOperator{\Frob}{Frob}
\DeclareMathOperator{\grFrob}{grFrob}
\DeclareMathOperator{\Hilb}{Hilb}

\DeclareMathOperator{\GL}{GL}
\DeclareMathOperator{\Sym}{Sym}
\DeclareMathOperator{\sgn}{sgn}

\DeclareMathOperator{\Char}{Char}
\DeclareMathOperator{\grChar}{grChar}

\DeclareMathOperator{\Span}{span}
\DeclareMathOperator{\wt}{wt}
\DeclareMathOperator{\down}{down}
\DeclareMathOperator{\level}{level}

\newcommand{\evalk}[2]{\left.#1\right|_{k\mapsto #2}}
\newcommand{\evalkj}[3]{\left.#1\right|_{k\mapsto #2,j\mapsto #3}}
\newcommand{\Z}{\mathbb{Z}}
\newcommand{\C}{\mathbb{C}}

\newcommand{\z}{\mathbf{z}}
\newcommand{\qq}{\mathbf{q}}
\newcommand{\uu}{\mathbf{u}}

\newcommand{\Cat}{\mathrm{Cat}}
\newcommand{\E}{\mathcal{E}}

\newcommand{\symm}{\mathfrak{S}}

\newcommand{\qbin}[3][q]{\genfrac{[}{]}{0pt}{}{#2}{#3}_{#1}}

\title{Combinatorial reciprocity for coinvariant rings}

\author[S. Bhattacharya]{Sutanay Bhattacharya}
\address{Department of Mathematics\\
         University of California, San Diego, La Jolla, CA, USA}
\email{subhattacharya@ucsd.edu}

\author[J. Lentfer]{John Lentfer}
\address{Department of Mathematics\\
         University of California, San Diego, La Jolla, CA, USA}
\email{jlentfer@ucsd.edu}

\begin{document}

\begin{abstract}
Stanley (1974) introduced the framework of \textit{combinatorial reciprocity theorems}, which are results that formally extend combinatorial functions $f(k)$ to include negative integer inputs, so that $f(-k)$ is equal to another combinatorial function $g(k)$, up to a sign. 
In this paper, we establish a reciprocity theory of this kind for the Frobenius series of a coinvariant ring, which is a symmetric function that records its structure as a symmetric group module. 
We prove a formula for the ``negative evaluation'' of a Frobenius series of a coinvariant ring, and consequently prove a conjecture of F.~Bergeron (2024) connecting the Frobenius series of the coinvariant ring in $k$ sets of commuting variables at the negative evaluation $k=-2$ with the Catalan numbers. 
In particular, its ``dimension'' is a Catalan number, up to a sign. 
We extend the final result to all irreducible real reflection groups. 
\end{abstract}

\maketitle

\section{Introduction}\label{sec:introduction}
Combinatorial reciprocity is a framework in combinatorics where evaluating a counting function $f(k)$, initially defined for just nonnegative integers $k$, at a negative integer $-k$ yields a counting function of a dual combinatorial problem $g(k)$, up to a sign:
\begin{equation}
    (-1)^* f(-k) = g(k).
\end{equation}
A simple example is the reciprocity between binomial and multichoose coefficients. Let $f(k) = \binom{k}{\ell}$ be the binomial coefficients, and let $g(k) = \left(\kern-.2em\binom{k}{\ell}\kern-.2em\right)=\binom{k+\ell-1}{\ell}$ be the multichoose coefficients, counting the multisets of $\{1,\ldots, k\}$ of size $\ell$. Then these are related by
\begin{equation}
     \binom{-k}{\ell}=(-1)^\ell \left(\kern-.3em\binom{k}{\ell}\kern-.3em\right).
\end{equation}
This theory was first studied comprehensively in \cite{StanleyReciprocity}, where Stanley compiled instances of this phenomenon and introduced the quite general \textit{Monster Reciprocity Theorem}.  
Examples of combinatorial reciprocity occur in the study of order polynomials of posets, Ehrhart theory, chromatic polynomials, and hyperplane arrangements, to name a few; see Beck--Sanyal~\cite{BeckSanyal} for a thorough general reference. 
Later works by Chapoton~\cite{Chapoton2013qanaloguesOE,Chapoton2026OnA}, Bajo--Beck--Vindas-Meléndez~\cite{bajo2024q}, and Reiner--Rhoades~\cite{RhoadesReiner} have uncovered $q$-refinements of these phenomena.

The objective of this paper is to exhibit a new appearance of combinatorial reciprocity in the theory of coinvariant rings. 
Coinvariant rings are central objects of study in algebraic combinatorics, well-known for their rich combinatorial and representation-theoretic structure. 
Consider $\C[x_1,\ldots, x_n]$, the ring of polynomials in $n$ variables, on which the symmetric group $\mathfrak S_n$ acts by permuting the variables. 
The \textit{classical coinvariant ring} is the quotient ring:
\begin{equation}\label{eq:(1,0)-coinv}
    R_n\coloneqq\C[x_1,\ldots, x_n]\left/\left(\C[x_1,\ldots, x_n]^{\mathfrak S_n}_+\right)\right.,
\end{equation}
where $\left(\C[x_1,\ldots, x_n]^{\mathfrak S_n}_+\right)$ denotes the ideal generated by $\mathfrak S_n$-invariant elements of $\C[x_1,\ldots, x_n]$ with zero constant term. 
Chevalley \cite{Chevalley} showed that $R_n$ affords the regular representation of $\mathfrak S_n$, and Borel \cite{Borel} proved that $R_n$ presents the cohomology of the type $A$ complete flag variety.

This construction has been extended to a more general setting with $k$ sets of commuting (\textit{bosonic}) variables and $j$ sets of anticommuting (\textit{fermionic}) variables (see \cite{Bergeron2020}). 
Specifically, fix $n \geq 1$, and consider any finite group $W\subseteq \GL(\C^n)$ acting on $V=\C^n$. Place coordinates so that
\begin{equation}
	\Sym\left((V^*)^{\oplus k}\right) \otimes \bigwedge\left((V^*)^{\oplus j}\right) = \C[\bm{x}^{(1)},\ldots,\bm{x}^{(k)},\bm{\theta}^{(1)},\ldots,\bm{\theta}^{(j)}],
\end{equation}
where the $\bm{x}^{(i)} = \{x^{(i)}_1,\ldots,x^{(i)}_n\}$ are sets of bosonic variables and the $\bm{\theta}^{(i)} = \{\theta^{(i)}_1,\ldots,\theta^{(i)}_n\}$ are sets of fermionic variables. 
Bosonic variables commute with all variables, while fermionic variables anticommute with all fermionic variables. 
That is, $x_j^{(i)}x_a^{(b)} = x_a^{(b)}x_j^{(i)}$, $x_j^{(i)}\theta_a^{(b)} = \theta_a^{(b)}x_j^{(i)}$, while $\theta_j^{(i)}\theta_a^{(b)} = -\theta_a^{(b)}\theta_j^{(i)}$. 
This implies that $(\theta_j^{(i)})^2 = 0$. 
The diagonal action of $W$ on $\C[\bm{x}^{(1)},\ldots,\bm{x}^{(k)},\bm{\theta}^{(1)},\ldots,\bm{\theta}^{(j)}]$ is given by $W$ acting on each set of variables simultaneously, transforming like the coordinate functions on $V$.
The \emph{$(k,j)$-bosonic-fermionic coinvariant ring} for $W$ is
\begin{equation}\label{eq:coinvariant-ring-def}
	R^{(k,j)}_{W}\coloneqq \C[\bm{x}^{(1)},\ldots,\bm{x}^{(k)}, \bm{\theta}^{(1)},\ldots,\bm{\theta}^{(j)}]/I^{(k,j)}_{W},
\end{equation}
where $I^{(k,j)}_{W}$ is the two-sided ideal generated by those diagonal $W$-invariants with no constant term. 
We write $R^{(k,j)}_n$ for the preeminent case of $W=\symm_n$ with action $w\cdot x^{(i)}_j=x^{(i)}_{w(j)}$, $w\cdot \theta^{(i)}_j=\theta^{(i)}_{w(j)}$.

The ring in equation~\eqref{eq:(1,0)-coinv} is the symmetric group case where $(k,j)=(1,0)$. 
The \textit{diagonal coinvariant ring} $R^{(2,0)}_n$, the first extension to multiple sets of variables, was studied first by Garsia and Haiman \cite{Haiman1994, GarsiaHaiman-remarkable}. 
The problem of proving its conjectural dimension was resolved later in Haiman's seminal paper \cite{Haiman2002} using the theory of Hilbert schemes of points in the complex plane. 
The Frobenius character of $R^{(2,0)}_n$ is $\nabla e_n$ \cite{Haiman2002}, where $\nabla$ is an eigenoperator on the Macdonald basis \cite{BergeronGarsia}.
The study of $R^{(2,0)}_n$ has led to a wealth of combinatorial, geometric, and algebraic research, including a proof of the celebrated \textit{Shuffle conjecture} \cite{HHLRU2005, CarlssonMellit2018}.

Incorporating both commuting and anticommuting variables, we obtain the \textit{superspace coinvariant ring} $R^{(1,1)}_n$, first introduced by N.~Bergeron, Colmenarejo, Li, Machacek, Sulzgruber, and Zabrocki, whose Frobenius series became the subject of the \textit{Fields conjectures}. 
The Frobenius series was determined in \cite{MuraiRhoadesWilson}, and recently was extended to the wreath product groups $\mathbb Z_r\wr\symm_n$ \cite{BR, BCJLR}.  

Several other cases have been considered in the literature: Kim--Rhoades studied the \textit{diagonal fermionic coinvariant ring} $R^{(0,2)}_n$ \cite{KimRhoades2022}. 
The sign character has been established for $R^{(0,3)}_n$ \cite{Lentfer2025}, $R^{(1,2)}_n$ \cite{GLO}, and $R^{(2,1)}_n$ \cite{GLM}. 
Conjectural work has been done on $R^{(3,0)}_n$ \cite{Haiman1994, Bergeron2013, BergeronPrevilleRatelle}, but little has been proven unconditionally.  

F.~Bergeron \cite{Bergeron2020, BergeronOPAC} analyzed the behavior of the rings $R^{(k,j)}_n$ as $k$ and $j$ vary, and conjectured that their decomposition as $\GL(\C^k)\times \GL(\C^j)\times\mathfrak S_n$-modules can be described in terms of certain universal coefficients that do not depend on $k,j$; this was proven in \cite{Lentfer-Supersymmetry}.
Motivated by this, we study the Frobenius series of $R^{(k,j)}_n$ as a function of $k$ and $j$ for fixed $n$. 
We show that this exhibits combinatorial reciprocity in the following sense. 
The coefficients of the ungraded Frobenius series of $R^{(k,j)}_n$ are polynomials in $k$ and $j$, and evaluating them at $-k$ and $-j$ corresponds to interchanging bosonic and fermionic variables and setting every grading variable to $-1$. 
We introduce two slightly different $q$-refinements of this observation. 
As a consequence, we prove a conjecture of F.~Bergeron that evaluating the dimension of $R^{(k,0)}_n$ at $k=-2$ yields signed Catalan numbers, and extend this observation to all irreducible real reflection groups $W$.

The paper is organized as follows. 
In Section~\ref{sec:preliminaries}, we review preliminaries on symmetric functions, super Schur functions, $q$-analogues and their negative evaluations, and representation theory.
In Sections~\ref{sec:main} and~\ref{sec:bergeron}, we prove our main results:
\begin{itemize}
    \item Theorem~\ref{thm:general-q-reciprocity} establishes a formula for a ``negative evaluation'' of the Frobenius series of a coinvariant ring: 
\begin{equation}
\begin{aligned}
    &\left.\grFrob(R_n^{(k,j)};1,\ldots, q^{k-1};1,\ldots, q^{j-1})\right|_{k\mapsto -k,j\mapsto -j}\\
&\qquad=\grFrob\left(R_n^{(j,k)};-\tfrac{1}{q},\ldots, -\tfrac{1}{q^j};-\tfrac{1}{q},\ldots, -\tfrac{1}{q^k}\right).
\end{aligned}
\end{equation}
\item Theorem~\ref{thm:q-Frob-Catalan} establishes a conjecture of F.~Bergeron, connecting the negative evaluation of the graded Frobenius series of $R_n^{(k,0)}$ at $k=-2$ with the Catalan numbers.
\item Theorem~\ref{thm:type-independent} extends the resulting formula for the dimension (Corollary~\ref{cor:Bergeron-dim}) to all irreducible real reflection groups, depending only on the rank.
\end{itemize}
We conclude with additional negative evaluations in Section~\ref{subsec:negative-eval}.

\section{Preliminaries}\label{sec:preliminaries}

\subsection{Super Schur functions}  We assume familiarity with the basics of symmetric function theory: standard references are  \cite{Macdonald} and \cite[Chapter 7]{StanleyEC2}. 
Recall the five standard bases for the ring of symmetric functions: the \textit{Schur functions} $s_\lambda$, the \textit{elementary symmetric functions} $e_\lambda$, the \textit{complete homogeneous symmetric functions} $h_\lambda$, the \textit{monomial symmetric functions} $m_\lambda$, and the \textit{power-sum symmetric functions} $p_\lambda$. 
Recall the \textit{Hall inner product} $\langle -,- \rangle$, which may be defined by $\langle s_\lambda, s_\mu \rangle = \delta_{\lambda, \mu}$, $\langle m_\lambda, h_\mu \rangle = \delta_{\lambda,\mu}$, or by $\langle p_\lambda, p_\mu \rangle = \delta_{\lambda, \mu} z_\lambda$, where $z_\lambda = \prod_j (m_j ! j^{m_j})$, and $m_j$ is the number of parts of $\lambda$ of size $j$.
Define the \textit{forgotten symmetric functions} $f_\lambda$ as the basis which is dual to the elementary basis, that is, by $\langle f_\lambda, e_\mu \rangle = \delta_{\lambda, \mu}$. While less-studied than the other standard bases, they have combinatorial descriptions due to \cite{Doubilet} and \cite{EgeciogluRemmel}, and have been recently studied in \cite{CelanoRhoades}.

Let $\lambda'$ denote the transpose of the partition $\lambda$. Let $\ell(\lambda)$ denote the \textit{length} of the partition. Let $s_{\lambda/\mu}$ denote the skew Schur function.

The \textit{omega involution} is a map $\omega$ on the ring of symmetric functions; it may be defined by $\omega (s_\lambda) = s_{\lambda'}$, by $\omega(e_\lambda) = h_\lambda$, by $\omega(m_\lambda) = f_\lambda$, or by $\omega(p_\lambda) = (-1)^{n - \ell(\lambda)} p_\lambda$ for $\lambda \vdash n$.

Consider infinite  alphabets of variables $\qq=(q_1,q_2,\ldots)$ and  $\uu=(u_1,u_2,\ldots)$. For any partition $\lambda$, the \textit{super Schur function} (also known as \textit{hook Schur function}) \cite{BereleRegev} is  defined as
\begin{equation}
    s_{\lambda}(\qq/\uu)\coloneqq\sum_{\mu\subseteq \lambda}s_{\mu}(\qq)s_{\lambda'/\mu'}(\uu),
\end{equation}
where $\mu\subseteq \lambda$ means the Young diagram of $\mu$ is contained in that of $\lambda$, and $s_{\lambda'/\mu'}$ denotes a skew Schur function.
The super Schur functions arise naturally as characters in the representation theory of general linear Lie superalgebras. 
Similarly to classical Schur functions, we use the notation $s_{\lambda}(x_1,\ldots, x_k\big/y_1,\ldots, y_\ell)$ to denote the evaluation of $s_\lambda(\qq/\uu)$ at $\qq=(x_1,\ldots, x_k,0,0,\ldots)$ and $\uu=(y_1,\ldots, y_\ell,0,0,\ldots)$. 
We list some useful properties of super Schur functions (see \cite{yang1998hook}).
\begin{proposition}\label{prop:super-schur-properties}
    We have 
    \begin{enumerate}
        \item $s_{\lambda}(x_1,\ldots,x_k\big/\varnothing)=s_{\lambda}(x_1,\ldots, x_k)$,
         \item $s_{\lambda}(\varnothing\big/y_1,\ldots,y_k)=s_{\lambda'}(y_1,\ldots, y_k)$,
        \item $s_{\lambda}(x_1,\ldots, x_k\big/ y_1,\ldots, y_\ell)=s_{\lambda'}(y_1,\ldots, y_\ell\big/x_1,\ldots, x_k)$.
    \end{enumerate}
\end{proposition}
The principal specialization of super Schur functions can be expressed in terms of \textit{standard $(k,\ell)$-tableaux}.
\begin{definition}[\cite{remmel1987permutation}]
  A \textit{standard $(k,\ell)$-tableau} of shape $\lambda$ is a filling of the Young diagram of $\lambda$ with  symbols $1<2<\cdots<k<1'<2'<\cdots <\ell'$ such that each symbol appears exactly once, and the elements in each row and column are in strictly increasing order. 
  The set of all such $(k,\ell)$-tableaux of shape $\lambda$ is denoted $\ST_{(k,\ell)}(\lambda)$.
  \end{definition}
  Next, we define some statistics on $\ST_{(k,\ell)}(\lambda)$.
  \begin{definition}[\cite{remmel1987permutation}]
      Given  $T\in \ST_{(k,\ell)}(\lambda)$, define 
  \begin{itemize}
      \item $\Des(T)\coloneqq\{i<k:\text{$i+1$ appears in a row strictly below $i$ in $T$}\}$,
      \item $\Codes(T)\coloneqq\{1,\ldots, k-1\}\setminus \Des(T)$,
      \item $\Des'(T)\coloneqq\{i<\ell:\text{$(i+1)'$ appears in a row strictly below $i'$ in $T$}\}$,
      \item $\Codes'(T)\coloneqq\{1,\ldots, \ell-1\}\setminus\Des'(T)$.
  \end{itemize}
  Further, set 
  \begin{equation}
  \begin{aligned}
      \des(T)&\coloneqq|\Des(T)|, & \maj(T)&\coloneqq\sum_{i\in \Des(T)}i,\\
      \codes'(T)&\coloneqq|\Codes'(T)|, & \comaj'(T)&\coloneqq\sum_{i\in \Codes'(T)}i.
  \end{aligned}
  \end{equation}
\end{definition}

Let $\ST(\lambda)\coloneqq\bigsqcup_{k+\ell=|\lambda|}\ST_{(k,\ell)}(\lambda)$. 
Given any $T\in \ST(\lambda)$, let $T_{\mathrm{U}}$ (resp. $T_{\mathrm{P}}$) denote the number of unprimed (resp. primed) symbols in $T$. 
If $T\in \ST_{(k,\ell)}(\lambda)$, then $T_{\mathrm{U}}=k$ and $T_{\mathrm{P}}=\ell$. 
Recall the $q$-Pochhammer symbol $(a;q)_n$, defined by 
\begin{equation}
    (a;q)_n\coloneqq(1-a)(1-aq)\cdots (1-aq^{n-1}).
\end{equation} 
We have the following. 
\begin{theorem}[{\cite[Thm.~4.4]{remmel1987permutation}}]\label{thm:q-eval of super schur}
\begin{equation}
    \sum_{T\in \ST(\lambda)}\frac{t^{\des(T)}q^{\maj(T)}s^{\codes'(T)}u^{\comaj'(T)}}{(t;q)_{T_{\mathrm{U}}+1}(s;u)_{T_{\mathrm{P}}+1}}=\sum_{k,j\ge 0}t^ks^j\cdot s_\lambda(1,q,\ldots, q^k/1,u,\ldots, u^j).
\end{equation}
\end{theorem}
\subsection{\texorpdfstring{$q$-combinatorics and negative $q$-evaluation}{q-combinatorics and negative q-evaluation}}

For $k \in \Z$, the $q$-integer is $[k]_q \coloneqq \frac{q^k-1}{q-1}$, so $[k]_q = 1 + q + \cdots + q^{k-1}$ when $k \geq 1$.
For any $n\in \Z$ and $k\in \Z_{\ge 0}$, the $q$-binomial coefficient is defined by 
\begin{equation}
    \qbin{n}{k}\coloneqq\frac{[n]_q\cdot [n-1]_q\cdots[n-k+1]_q}{[k]_q[k-1]_q\cdots [1]_q}.
\end{equation}
Two identities that will be useful later are:
\begin{equation}\label{eq:q-Pochhammer-identity}
    \frac{1}{(t;q)_{m+1}}=\sum_{\alpha\ge 0}t^\alpha\qbin{m+\alpha}{m}
\end{equation} 
where $m\in \Z_{\ge 0}$, and 
\begin{equation}\label{eq:neg q-binom}
    \qbin{-n+k-1}{k}=(-1)^kq^{-\binom{k}2-k}\qbin[\frac{1}{q}]{n}{k},
\end{equation}
for $n\in \Z$, $k\in \Z_{\ge 0}$.

The functions of $k$ that we consider depend on $k$ only through the expression $[k]_q$, and we evaluate them at negative integers by simply replacing $[k]_q$ with $[-k]_q$.
\begin{definition}\label{def:q-negation}
A function $f:\Z_{\ge 0}\to \C(q)$ is called \textit{$q$-Laurent polynomial} in $k$ if there exists a Laurent polynomial $F\in\C(q)[x,x^{-1}]$ such that $f(k)=F\left([k]_q\right)$ for all $k\in \Z_{\ge 0}$. 
If we further have $F \in \C(q)[x]$, then $f$ is a \textit{$q$-polynomial} in $k$.
For $m\in \Z$, define its \textit{evaluation} at $m$ via 
    \begin{equation}
        \evalk{f(k)}{m}\coloneqq F([m]_q).
    \end{equation}
\end{definition}
The elements $[k]_q$ for $k \geq 0$ are distinct elements of $\C(q)$, so $F$ is determined by $f$, and the evaluation is well-defined.
Sums and products of $q$-Laurent polynomials in $k$ are still $q$-Laurent polynomials in $k$. 
For $q$-polynomials, this also aligns with the setting of Chapoton's $q$-analogues of Ehrhart polynomials (see \cite{Chapoton2013qanaloguesOE} and \cite{BeckKunze}).
Evaluation at $m$ commutes with taking sums and products, since $F \mapsto F([m]_q)$ is a ring homomorphism.
We will often write $f(m)$ for $\evalk{f(k)}{m}$ when there is no risk of ambiguity.
It is easy to verify the following.

\begin{lemma}\label{lem:-k-ints}
    Fix integers $m$, $n \geq 0$, and $r \geq 1$.
    \begin{enumerate}
        \item $[k+m]_q$ and $\qbin{k+m}{n}$ are $q$-polynomials in $k$, and 
        $\evalk{[k+m]_q}{-k} = [-k+m]_q$ and $\evalk{\qbin{k+m}{n}}{-k} = \qbin{-k+m}{n}$.
        \item $q^{mk}$ is a $q$-Laurent polynomial in $k$, and $\evalk{q^{mk}}{-k} = q^{-mk}$.
        \item If $f$ is a $q$-Laurent polynomial in $k$, then so is $\left[f(k)\right]_{q\mapsto q^r}$, and $\evalk{\left[f(k)\right]_{q\mapsto q^r}}{-k} = \left[f(-k)\right]_{q\mapsto q^r}$.
        \item If $f$ is a $q$-Laurent polynomial in $k$ with no pole at $q=1$, then $f(k)|_{q=1}$ is a polynomial in $k$, and $\evalk{f(k)|_{q=1}}{-k} = f(-k)|_{q=1}$.
    \end{enumerate}
\end{lemma}

\begin{remark}\label{rem:bivariate}
    The above extends easily to two (or more) variables. 
    A function $f:\Z_{\ge 0}^2\to \C(q)$ is a $q$-Laurent polynomial in $k$ and $j$ if there exists $F\in \C(q)[x^{\pm 1},y^{\pm 1}]$ such that $f(k,j)=F([k]_q,[j]_q)$ for all $k,j \geq 0$. 
    Furthermore, it is also a $q$-polynomial in $k$ and $j$ if $F \in \C(q)[x,y]$.
    Its evaluation at any $(m,n) \in \Z^2$ is
    \begin{equation}
        \evalkj{f(k,j)}{m}{n}\coloneqq F([m]_q,[n]_q) = f(m,n).
    \end{equation}
    The natural analogues of the statements above also hold.
\end{remark}

\subsection{Representation theory of coinvariant rings}
Recall the setting defined in the introduction. 
For a multigraded $W$-module
\begin{equation}
    R=\bigoplus_{\substack{a_1,\ldots, a_k\ge 0\\ b_1,\ldots, b_j\ge 0}}R_{\substack{a_1,\ldots, a_k;b_1,\ldots, b_j}},
\end{equation}
its \textit{multigraded Hilbert series} is 
\begin{equation}
    \Hilb(R;\qq;\uu)\coloneqq\sum_{\substack{a_1,\ldots, a_k\ge 0\\ b_1,\ldots, b_j\ge 0}}\dim\left(R_{a_1,\ldots, a_k;b_1,\ldots, b_j}\right)\cdot q_1^{a_1}\cdots q_k^{a_k} u_1^{b_1}\cdots u_j^{b_j},
\end{equation}
and its \textit{multigraded character series} is defined as 
\begin{equation}
    \grChar(R;\qq;\uu)\coloneqq\sum_{\substack{a_1,\ldots, a_k\ge 0\\ b_1,\ldots, b_j\ge 0}}\Char\left(R_{a_1,\ldots, a_k;b_1,\ldots, b_j}\right)\cdot q_1^{a_1}\cdots q_k^{a_k} u_1^{b_1}\cdots u_j^{b_j},
\end{equation}
where $\Char(-)$ is the usual $W$-character. 
When $W=\mathfrak S_n$, the Frobenius characteristic map $\Frob(-)$ sends each irreducible module isomorphic to the Specht module $S^\lambda$ to the symmetric function $s_{\lambda}(\z)$ over an infinite auxiliary alphabet $\z=(z_1,z_2,\ldots)$, leading to the \textit{multigraded Frobenius series}
\begin{equation}
    \grFrob(R;\qq;\uu)\coloneqq\sum_{\substack{a_1,\ldots, a_k\ge 0\\ b_1,\ldots, b_j\ge 0}}\Frob\left(R_{a_1,\ldots, a_k;b_1,\ldots, b_j}\right)\cdot q_1^{a_1}\cdots q_k^{a_k} u_1^{b_1}\cdots u_j^{b_j}.
\end{equation}
Evaluating this at $\qq=(1^k)$ and $\uu=(1^j)$ recovers the usual ungraded Frobenius characteristic.

When $R=R^{(k,j)}_W$ in particular, its graded character series is symmetric in the $q$-variables and $u$-variables separately, due to the symmetry between the $k$ (resp. $j$) sets of commuting (resp. anticommuting) variables. 
It follows that $\grChar(R^{(k,j)}_W)$ can be written as an $s_\lambda(\qq)\cdot s_\mu(\uu)$-linear combination of $W$-characters. 
More can be said, by \textit{diagonal supersymmetry}, conjectured in~\cite[Conj.~1]{Bergeron2020} and proven in~\cite{Lentfer-Supersymmetry}.
Denote the set of partitions $\lambda$ with length $\ell(\lambda)\le n$ which satisfy $\lambda_{k+1}\le j$ by $P(k,j,n)$. 
\begin{theorem}[{\cite[Thm.~1.2]{Lentfer-Supersymmetry}}]\label{thm:DSS-W}
     Fix a positive integer $n$ and a finite group $W\subseteq \GL(\mathbb C^n)$. 
    For partitions $\lambda$ with $\ell(\lambda) \leq n$, and indices $\mu$ of irreducible $W$-characters $\chi^\mu$, there exist nonnegative integer coefficients $c_{\lambda\mu}$ such that for any $(k,j)$, the multigraded character of $R_W^{(k,j)}$ is
\begin{equation}\label{eq:theorem}
    \grChar(R_W^{(k,j)}; \mathbf{q};\mathbf{u}) = \sum_{\lambda \in P(k,j,n)} \sum_{\mu} c_{\lambda\mu} s_\lambda(\mathbf{q}/\mathbf{u})\chi^\mu.
\end{equation}
\end{theorem}
In the case of the symmetric group, this becomes the following.
\begin{theorem}[{\cite[Cor.~1.3]{Lentfer-Supersymmetry}}]\label{thm:DSS}
    Fix a positive integer $n$. 
    For partitions $\lambda$ with $\ell(\lambda) \leq n$, and $\mu \vdash n$, there exist nonnegative integer coefficients $c_{\lambda\mu}$ such that for any $(k,j)$, the multigraded Frobenius series of $R_n^{(k,j)}$ is
\begin{equation}
    \grFrob(R_n^{(k,j)}; \mathbf{q};\mathbf{u}) = \sum_{\lambda \in P(k,j,n)} \sum_{\mu \vdash n} c_{\lambda\mu} s_\lambda(\mathbf{q}/\mathbf{u})s_\mu(\mathbf{z}).
\end{equation}
\end{theorem}
Importantly, the coefficients $c_{\lambda\mu}$ are independent of $k,j$. 
Further, if we let $k,j$ grow while holding $n$ constant, we obtain a stable expression in $k,j$ where only finitely many $\lambda,\mu$ appear \cite[proof of Cor.~3.2]{Lentfer-Supersymmetry}. 
The same argument applies to any finite group $W$: if $c_{\lambda\mu} \neq 0$, then $\lambda_1$ is at most the top degree of $R_W^{(1,0)}$, so only finitely many $\lambda$ appear in Theorem~\ref{thm:DSS-W}.

Fix $n \geq 1$. For integers $k,j \geq 0$, set 
\begin{equation}\label{eq:def-Ekjn}
    \E(k,j;n)\coloneqq\grFrob(R_n^{(k,j)};1^k;1^j),
\end{equation}
where $1^k$ denotes $k$ letters equal to $1$.
This is the ungraded Frobenius series of $R_n^{(k,j)}$. 
Recall the classical \textit{hook-content} formula
\begin{equation}
    s_\mu(1^k)=\prod_{(i,l)\in\mu}\frac{k+l-i}{h_{il}(\mu)},
\end{equation}
where $h_{il}(\mu)$ is the hook-length associated with the cell $(i,l)$ (see \cite[Cor.~7.21.4]{StanleyEC2}). 
Thus $s_\mu(1^k)$ is a polynomial in $k$.
Since a skew Schur function is an integer combination of Schur functions, $s_{\lambda'/\mu'}(1^j)$ is a polynomial in $j$, so $s_\lambda(1^k/1^j)$ is a polynomial in $k$ and $j$. 
Furthermore, $s_\lambda(q_1,\ldots,q_k/u_1,\ldots,u_j) = 0$ unless $\lambda_{k+1} \leq j$ \cite{BereleRegev}, so by Theorem~\ref{thm:DSS}, 
\begin{equation}\label{eq:E-expansion}
    \E(k,j;n) = \sum_{\lambda,\mu} c_{\lambda\mu}\, s_\lambda(1^k/1^j)\, s_\mu(\z),
\end{equation}
and each coefficient $c_{\lambda \mu} s_\lambda(1^k/ 1^j)$ of $\E(k,j;n)$ is a polynomial in $k$ and $j$.

A priori, $\E(-k,-j;n)$ does not have a representation theoretic meaning, since it appears to refer to the ungraded Frobenius series of a coinvariant ring with $-k$ sets of bosonic variables and $-j$ sets of fermionic variables, which is nonsensical.
Yet evaluating each coefficient at $-k$ and $-j$ defines $\E(-k,-j;n)$ for all $k,j \geq 0$; this will be the foundation of our combinatorial reciprocity results.

We will also look at two ways to $q$-refine $\E(k,j;n)$. 
The first is obtained by replacing $1^k$ and $1^j$ in \eqref{eq:def-Ekjn} with increasing powers of $q$:
\begin{equation}
    \E^q(k,j;n)\coloneqq\grFrob(R_n^{(k,j)};1,q,\ldots, q^{k-1};1,q,\ldots, q^{j-1}).
\end{equation} 
In line with other $q$-refinements considered in existing literature (see \cite{BergeronOPAC}), we will also look at a \textit{balanced} $q$-refinement:
\begin{equation}
    \E^q_{\pm}(k,j;n)\coloneqq\grFrob(R_n^{(k,j)};q^{1-k},q^{3-k},\ldots, q^{k-1};q^{1-j},q^{3-j},\ldots, q^{j-1}).
\end{equation}
Both $\E^q(k,j;n)$ and $\E^q_{\pm}(k,j;n)$ are symmetric functions in $\z$ whose coefficients are Laurent polynomials in $q$, and both specialize to $\E(k,j;n)$ at $q=1$.
Furthermore, the balanced series $\E^q_{\pm}(k,j;n)$ is invariant under $q \mapsto q^{-1}$.
By Theorem~\ref{thm:DSS}, an expansion analogous to equation~\eqref{eq:E-expansion} holds, that is,
\begin{equation}
    \E^q(k,j;n) = \sum_{\lambda,\mu} c_{\lambda\mu}\, s_\lambda(1,\ldots,q^{k-1}/1,\ldots,q^{j-1})\, s_\mu(\z),
\end{equation}
and
\begin{equation}
    \E^q_{\pm}(k,j;n) = \sum_{\lambda,\mu} c_{\lambda\mu}\, s_\lambda(q^{1-k},\ldots,q^{k-1}/q^{1-j},\ldots,q^{j-1})\, s_\mu(\z).
\end{equation}
We will see in Section~\ref{sec:main} that $\E^q(k,j;n)$ is a $q$-polynomial in $k$ and $j$ (Lemma~\ref{lem:super-schur-negative}), and that $\E^q_\pm(k,j;n)$ is a $q$-Laurent polynomial in $k$ and $j$ (Proposition~\ref{prop:balanced-q-reciprocity}).
Thus for $k, j \geq 0$, the expressions
\begin{equation}
    \E^q(-k,-j;n)\coloneqq\evalkj{\E^q(k,j;n)}{-k}{-j}\quad\text{and} \quad\E^q_\pm(-k,-j;n)\coloneqq\evalkj{\E^q_\pm(k,j;n)}{-k}{-j}
\end{equation}
 are well-defined by evaluating each coefficient as in Definition~\ref{def:q-negation} and Remark~\ref{rem:bivariate}. 

\section{General reciprocity results}\label{sec:main}

\subsection{Bosonic-fermionic reciprocity}\label{subsec:bosonic-fermionic}
We prepare for our main theorem by showing how to evaluate a specialization of the super Schur functions at negative values.

\begin{lemma}\label{lem:super-schur-negative}
    Fix a partition $\lambda$. The assignment $(k,j) \mapsto s_{\lambda}(1,\ldots, q^{k-1}\big/1,\ldots, q^{j-1})$ is a $q$-polynomial in $k$ and $j$, and for all $k,j \geq 0$,
    \begin{equation}
        \evalkj{s_{\lambda}(1,\ldots, q^{k-1}\big/1,\ldots, q^{j-1})}{-k}{-j}=s_{\lambda'}\left(-\tfrac{1}{q},\ldots, -\tfrac{1}{q^k}\big/{-\tfrac{1}{q}},\ldots, -\tfrac{1}{q^j}\right).
    \end{equation}
\end{lemma}
\begin{proof}
    Using Theorem~\ref{thm:q-eval of super schur}, for $k,j \geq 1$ we have
    \begin{equation}\label{eq:s-lambda expansion}
    \begin{aligned}
        &s_{\lambda}(1,\ldots, q^{k-1}/1,\ldots, q^{j-1})\\
        &\quad=[t^{k-1}s^{j-1}]\sum_{T\in \ST(\lambda)}\frac{t^{\des(T)}q^{\maj(T)}}{(t;q)_{T_{\mathrm{U}}+1}}\cdot \frac{s^{\codes'(T)}q^{\comaj'(T)}}{(s;q)_{T_{\mathrm{P}}+1}}\\
        &\quad=[t^{k-1}s^{j-1}]\sum_{\substack{T\in \ST(\lambda)\\ \alpha,\beta\ge 0}}t^{\des(T)+\alpha}q^{\maj(T)}\qbin{T_{\mathrm{U}}+\alpha}{T_{\mathrm{U}}}s^{\codes'(T)+\beta}q^{\comaj'(T)}\qbin{T_{\mathrm{P}}+\beta}{T_{\mathrm{P}}}\\
        &\quad=\sum_{T\in \ST(\lambda)}q^{\maj(T)}\qbin{T_{\mathrm{U}}+k-1-\des(T)}{T_{\mathrm{U}}}q^{\comaj'(T)}\qbin{T_{\mathrm{P}}+j-1-\codes'(T)}{T_{\mathrm{P}}}.
    \end{aligned}
    \end{equation}
    This derivation of equation~\eqref{eq:s-lambda expansion} requires $k,j \geq 1$.
    Both sides are $q$-polynomials in $k$ and $j$, by Lemma~\ref{lem:-k-ints}, and the Jacobi--Trudi identity, since $h_r(1,q,\ldots,q^{k-1}) = \qbin{k+r-1}{r}$ for all $k,r \geq 0$.
    Since two $q$-polynomials in $k$ and $j$ that agree for all $k,j \geq 1$ are equal, equation~\eqref{eq:s-lambda expansion} must hold for all $k,j \geq 0$. 
    
    By Lemma~\ref{lem:-k-ints}, we may substitute $k\mapsto -k$ and $j\mapsto -j$ in the $q$-binomial coefficients. 
    Thus
    \begin{equation}\label{eq:negated-expansion}
        \begin{aligned}
        &\evalkj{s_{\lambda}(1,\ldots, q^{k-1}/1,\ldots, q^{j-1})}{-k}{-j}\\
        &\quad=\sum_{T\in \ST(\lambda)}q^{\maj(T)}\qbin{T_{\mathrm{U}}-k-1-\des(T)}{T_{\mathrm{U}}}q^{\comaj'(T)}\qbin{T_{\mathrm{P}}-j-1-\codes'(T)}{T_{\mathrm{P}}}\\
        &\quad=(-q)^{-|\lambda|}\sum_{T\in \ST(\lambda)}q^{\maj(T)-\binom{T_{\mathrm{U}}}{2}}\qbin[\frac{1}{q}]{k+\des(T)}{T_{\mathrm{U}}} q^{\comaj'(T)-\binom{T_{\mathrm{P}}}{2}}\qbin[\frac{1}{q}]{j+\codes'(T)}{T_{\mathrm{P}}},
    \end{aligned}
    \end{equation}
    where we have used equation~\eqref{eq:neg q-binom} in the last line.
    Let $T'$ denote the conjugate of $T$.
    Then the descents in $T$ are exactly the non-descents of $T'$. 
    Thus we have $\maj(T)+\maj(T')=\binom{T_{\mathrm{U}}}{2}$, $T_{\mathrm{U}}=T_{\mathrm{U}}'$, and if $T_{\mathrm{U}} \geq 1$ then $\des(T)+\des(T')=T_{\mathrm{U}}-1$.
    Similarly, $\comaj'(T)+\comaj' (T')=\binom{T_{\mathrm{P}}}{2}$, $ T_{\mathrm{P}}=T_{\mathrm{P}}'$, and if $T_{\mathrm{P}} \geq 1$ then $\codes' (T)+\codes' (T')=T_{\mathrm{P}}-1$.
    Using these, the sum in the last line of equation~\eqref{eq:negated-expansion} is equal to
    \begin{equation}
        \sum_{T'\in \ST(\lambda')}q^{-\maj(T')}\qbin[\frac{1}{q}]{T_{\mathrm{U}}'+k-1-\des(T')}{T_{\mathrm{U}}'} q^{-\comaj'(T')}\qbin[\frac{1}{q}]{T_{\mathrm{P}}'+j-1-\codes'(T')}{T_{\mathrm{P}}'},
    \end{equation} 
    which is $s_{\lambda'}\big(1,\ldots, (\tfrac1q)^{k-1}\big/1,\ldots, (\tfrac1q)^{j-1}\big)$ by equation~\eqref{eq:s-lambda expansion} after applying $q\mapsto 1/q$.
    Multiplying by $(-q)^{-|\lambda|}$ gives $s_{\lambda'}\left(-\tfrac{1}{q},\ldots, -\tfrac{1}{q^k}\big/{-\tfrac{1}{q}},\ldots, -\tfrac{1}{q^j}\right)$, as desired.
\end{proof}

\subsection{\texorpdfstring{$q$}{q}-reciprocity for coinvariant rings}\label{subsec:q-reciprocity}
We are now ready to show a $q$-refinement of the proposed combinatorial reciprocity.
\begin{theorem}\label{thm:general-q-reciprocity}
    For nonnegative integers $k,j$, we have \begin{equation}\E^q(-k,-j;n)=\grFrob\left(R_n^{(j,k)};-\tfrac{1}{q},\ldots, -\tfrac{1}{q^j};-\tfrac{1}{q},\ldots, -\tfrac{1}{q^k}\right).\end{equation}
\end{theorem}
\begin{proof}
    We have 
    \begin{equation}
    \grFrob(R_n^{(k,j)};1,\ldots, q^{k-1};1,\ldots, q^{j-1})=\sum_{\lambda,\mu}c_{\lambda\mu}s_{\lambda}(1,\ldots, q^{k-1}/1,\ldots, q^{j-1})s_{\mu}(\z),
    \end{equation}
    where $\mu\vdash n$, and $\lambda$ runs over a finite set of partitions satisfying $\ell(\lambda)\le n$.
    Therefore, by Lemma~\ref{lem:super-schur-negative}, Proposition~\ref{prop:super-schur-properties}, and Theorem~\ref{thm:DSS} for $R_n^{(j,k)}$, we write 
    \begin{equation}
    \begin{aligned}
        &\left.\grFrob(R_n^{(k,j)};1,\ldots, q^{k-1};1,\ldots, q^{j-1})\right|_{k\mapsto -k,j\mapsto -j}\\
        &\qquad=\sum_{\lambda,\mu}c_{\lambda\mu}s_{\lambda'}\left(-\tfrac{1}{q},\ldots, -\tfrac{1}{q^k}/-\tfrac{1}{q},\ldots, -\tfrac{1}{q^j}\right)s_{\mu}(\z)\\
        &\qquad=\sum_{\lambda,\mu}c_{\lambda\mu}s_{\lambda}\left(-\tfrac{1}{q},\ldots, -\tfrac{1}{q^j}/-\tfrac{1}{q},\ldots, -\tfrac{1}{q^k}\right)s_{\mu}(\z)\\
        &\qquad=\grFrob\left(R_n^{(j,k)};-\tfrac{1}{q},\ldots, -\tfrac{1}{q^j};-\tfrac{1}{q},\ldots, -\tfrac{1}{q^k}\right).
    \end{aligned}
    \end{equation}
\end{proof}
Setting $q=1$ in the theorem yields the analogous result for the ungraded Frobenius series.

\begin{corollary}\label{cor:E(k,j,n)}
    For nonnegative integers $k,j$, we have
    \begin{equation}
    \E(-k,-j;n)=\grFrob(R_n^{(j,k)};-1^j;-1^k),
    \end{equation}
    where $-1^j$ denotes $j$ letters equal to $-1$.
\end{corollary}
Since taking the Hall inner product of the multigraded Frobenius series with $h_{(1^n)}(\z)$ yields the multigraded Hilbert series, we obtain the following corollary.

\begin{corollary}\label{cor:Hilb}
    For nonnegative integers $k,j$, we have
    \begin{equation}
        \begin{aligned}
        &\evalkj{\Hilb(R_n^{(k,j)};1,\ldots, q^{k-1};1,\ldots, q^{j-1})}{-k}{-j}\\
        &\qquad=\Hilb\left(R_n^{(j,k)};-\tfrac{1}{q},\ldots, -\tfrac{1}{q^j};-\tfrac{1}{q},\ldots, -\tfrac{1}{q^k}\right).
    \end{aligned}
    \end{equation}
    In particular, setting $q=1$ yields 
    \begin{equation}
    \left.\dim R_n^{(k,j)}\right|_{k\mapsto -k,j\mapsto -j}=\sum_{d \geq 0}(-1)^d \dim \left(R_n^{(j,k)}\right)_d
    \end{equation}
    where $(M)_d$ denotes the total degree $d$ component  of a graded vector space $M$.
\end{corollary}

We give an example.
\begin{example}
    Let $n = 2$. 
    A basis for $R_2^{(k,j)}$ can be taken to be $x^{(i)}_1-x^{(i)}_2$ for all $1 \leq i \leq k$ and $\theta^{(i)}_1-\theta^{(i)}_2$ for all $1 \leq i \leq j$, along with $1$.
    By considering the $\mathfrak{S}_2$-action, we obtain
    \begin{equation}
        \grFrob(R_2^{(k,j)};\qq;\uu) = s_{(2)}(\z) + (q_1+\cdots+q_k+u_1+\cdots+u_j) s_{(1,1)}(\z),
    \end{equation}
    so, in other notation, $\E^q(k,j;2) = s_{(2)}(\z) + ([k]_q+[j]_q) s_{(1,1)}(\z)$.
    Since $[-k]_q = -(q^{-1}+q^{-2}+\cdots+q^{-k})$, we have that
    \begin{equation}
        \E^q(-k,-j;2) = s_{(2)}(\z) - \left(\tfrac{1}{q}+\cdots+\tfrac{1}{q^k}+\tfrac{1}{q}+\cdots+\tfrac{1}{q^j}\right)s_{(1,1)}(\z),
    \end{equation}
    which is $\grFrob\big(R_2^{(j,k)};-\tfrac{1}{q},\ldots,-\tfrac{1}{q^j};-\tfrac{1}{q},\ldots,-\tfrac{1}{q^k}\big)$, as expected by Theorem~\ref{thm:general-q-reciprocity}.
\end{example}

The balanced $q$-refined series satisfies a more elegant reciprocity.
\begin{proposition}\label{prop:balanced-q-reciprocity}
    The series $\E^q_{\pm}(k,j;n)$ is a $q$-Laurent polynomial in $k$ and $j$. 
    For nonnegative integers $k,j$, we have
    \begin{equation}
        \E^q_{\pm}(-k,-j;n)=\grFrob\left(R_n^{(j,k)};-q^{1-j},-q^{3-j},\ldots, -q^{j-1};-q^{1-k},-q^{3-k},\ldots, -q^{k-1}\right).
    \end{equation}
\end{proposition}

\begin{proof}
    Let us abbreviate $X_k \coloneqq (q^{1-k},q^{3-k},\ldots,q^{k-1})$. 
    Let $-X_k$ denote the alphabet obtained from $X_k$ by negating each letter.

    Fix a partition $\nu$.
    Since $s_\nu$ is homogeneous of degree $|\nu|$, we have
    \begin{equation}
        s_{\nu}(X_k)=q^{|\nu|} q^{-|\nu|k} \cdot \left[s_{\nu}(1,q,\ldots, q^{k-1})\right]_{q\mapsto q^2}.
    \end{equation}
    By Lemma~\ref{lem:super-schur-negative} at $j=0$ and Lemma~\ref{lem:-k-ints}, this is a $q$-Laurent polynomial in $k$, and
        \begin{equation}
    \begin{aligned}
        \evalk{s_{\nu}(X_k)}{-k}&=q^{|\nu|}q^{|\nu|k}\cdot \left[s_{\nu'}\left(-\tfrac{1}q,\ldots, -\tfrac{1}{q^{k}}\right)\right]_{q\mapsto q^2}\\
        &=q^{|\nu|(k+1)}s_{\nu'}\left(-\tfrac{1}{q^2},\ldots, -\tfrac{1}{q^{2k}}\right)=s_{\nu'}(-X_k).
    \end{aligned}
    \end{equation}
    Recall that a skew Schur function is an integral combination of Schur functions. 
    Since the involution $\omega$ sends $s_\nu$ to $s_{\nu'}$ and $s_{\lambda'/\mu'}$ to $s_{\lambda/\mu}$, we have ${s_{\lambda'/\mu'}(X_j)}|_{j \mapsto -j} = s_{\lambda/\mu}(-X_j)$ for all partitions $\mu \subseteq \lambda$.
    By the definition of the super Schur function, $s_\lambda(X_k/X_j)$ is a $q$-Laurent polynomial in $k$ and $j$, and
    \begin{equation}
        \evalkj{s_\lambda(X_k/X_j)}{-k}{-j} = \sum_{\mu \subseteq \lambda} s_{\mu'}(-X_k)\, s_{\lambda/\mu}(-X_j) = s_{\lambda'}(-X_k/{-X_j})= s_\lambda(-X_j/{-X_k}),
    \end{equation}
    where we applied Proposition~\ref{prop:super-schur-properties}.
    Finally, applying Theorem~\ref{thm:DSS} completes the proof.
\end{proof}

We relate these results to the reciprocity theorems of \cite{StanleyReciprocity}.
\begin{remark}\label{rem:stanley}
    Lemma~\ref{lem:super-schur-negative} can also be deduced from Stanley's reciprocity theorem for $(P,\omega)$-partitions \cite[Prop.~5.1 and Prop.~5.2]{StanleyReciprocity}, where swapping bosonic and fermionic variables in Theorem~\ref{thm:general-q-reciprocity} corresponds to interchanging weak and strict inequalities.
    This reciprocity theorem for $(P,\omega)$-partitions is a consequence of \cite[Prop.~8.3]{StanleyReciprocity}, which in turn follows from the Monster Reciprocity Theorem \cite[Thm.~10.2, Prop.~10.4, and Prop.~11.6]{StanleyReciprocity}.
\end{remark}

\section{A conjecture of F.~Bergeron}\label{sec:bergeron}
In \cite{BergeronOPAC}, F.~Bergeron considered the evaluation of $\E(k,0;n)$ at negative values of $k$, recording an observation at $k=-1$ and a conjecture at $k=-2$. 
Given the results of the previous section, these values are dictated by the coinvariant ring with $-k$ sets of fermionic variables. We begin by evaluating $\E(-1,0;n)$, recovering his observation \cite[Section 2.4]{BergeronOPAC}.
\begin{proposition}
We have $\E(-1,0;n)=p_n(\z)$.
\end{proposition}
\begin{proof}
    By Corollary~\ref{cor:E(k,j,n)}, the left-hand side equals $\grFrob(R^{(0,1)}_n;\varnothing;-1)$. It is well known (see \cite[Lem.~4.10]{HaglundSergel}) that 
    \begin{equation}
        \grFrob(R^{(0,1)}_n;\varnothing;u)=\sum_{0\le i\le n-1}u^i s_{(n-i,1^i)}(\z).
    \end{equation}
    Apply the Murnaghan--Nakayama rule, which says that
    \begin{equation}
        p_n(\z)=\sum_{0\le i\le n-1}(-1)^i s_{(n-i,1^i)}(\z),
    \end{equation}
    to complete the proof.
\end{proof}

\subsection{Motzkin left factors}\label{subsec:Motzkin}
Next, we evaluate $\E(-2,0;n)$, which by Corollary~\ref{cor:E(k,j,n)} is determined by $R^{(0,2)}_n$. 
We recall some facts on its associated Motzkin path model from Kim--Rhoades \cite{KimRhoades2022}.

Let $P(n)$ be the set of lattice paths $p=(s_1,\ldots, s_n)$ starting at $(0,0)$ with exactly $n$ steps, where each step $s_i$ is either an up-step $(1,1)$, a down-step $(1,-1)$, or a level step $(1,0)$, such that $p$ never goes below the $x$-axis. 
We call such a path $p$ a \textit{Motzkin left factor} (see \cite{josuat2011crossings}). 
Define the $q$-weight of $p$ by 
\begin{equation}
\wt_q(p)\coloneqq\left(q+\frac1q\right)^{\level(p)},
\end{equation}
where $\level(p)$ denotes the number of level steps of $p$.

Now, following \cite[Section~2.5]{BergeronOPAC}, for $n \geq 0$ define the polynomial
    \begin{equation}
    C_n(q)\coloneqq\sum_{1\le i\le 2n+1}\binom{n}{\lfloor(i-1)/2\rfloor}\binom{n}{\lfloor i/2\rfloor}q^{i-1}.
    \end{equation}
Let $\Cat_n \coloneqq \frac{1}{n+1}\binom{2n}{n}$ denote the $n$th \textit{Catalan number} (see \cite{StanleyCatalan} for their history and numerous combinatorial interpretations). 
One can check that $C_n(-1) = \Cat_n$, while $C_n(1) = \binom{2n+1}{n}$, so $C_n(q)$ can be thought of as a ``$-q$-analogue'' of the Catalan numbers.
It is distinct from the two most common $q$-analogues of $\Cat_n$.
\textit{MacMahon's $q$-Catalan number} is $\frac{1}{[n+1]_q}\qbin{2n}{n}$ \cite{MacMahon}, while the \textit{Carlitz--Riordan $q$-Catalan number} is the generating function of the area statistic on all Dyck paths of semilength $n$ \cite{CarlitzRiordan} (see \cite{FurlingerHofbauer} or \cite{Haglund2008} for further discussion of these).

\begin{lemma}\label{lem:motzkin-weight-sum}
    We have 
    \begin{equation}
    \sum_{p\in P(n)}\wt_q(p)=q^{-n} C_n(q).
    \end{equation}
\end{lemma}

\begin{proof}
    The number of paths in $P(n)$ with exactly $k$ level steps is $\displaystyle\binom{n}{k}\binom{n-k}{\left\lfloor\frac{n-k}{2}\right\rfloor}$ (see \cite[A107230]{OEIS}). 
    Thus
\begin{equation}\label{eq:gf-of-weights}
\sum_{p\in P(n)}\wt_q(p)= \sum_{0\le k\le n}\binom{n}{k}\binom{n-k}{\left\lfloor\frac{n-k}{2}\right\rfloor}\left(q+1/q\right)^k=\sum_{\substack{0\le k\le n\\ 0\le m\le k}}\binom{n}{k}\binom{n-k}{\left\lfloor\frac{n-k}{2}\right\rfloor}\binom{k}{m}q^{2m-k}.
\end{equation}
    Take $\ell\ge 0$. 
    The coefficient of $q^\ell$ in equation~\eqref{eq:gf-of-weights} is 
    \begin{equation}
        \begin{aligned}
    \sum_{\ell\le m\le \left\lfloor\frac{n+\ell}{2}\right\rfloor}{\binom{n}{2m -\ell}\binom{n-2m+\ell}{\left\lfloor\frac{n-2m+\ell}{2}\right\rfloor}\binom{2m-\ell}{m}}
    =\binom{n}{\left\lfloor\frac{n+\ell}{2}\right\rfloor}\binom{n}{\left\lfloor\frac{n+\ell+1}{2}\right\rfloor
    },
\end{aligned}
    \end{equation}
    after a bit of algebra.
The case $\ell < 0$ follows since both sides are invariant under $q \mapsto q^{-1}$.
Finally, reindexing and comparing with the definition of $C_n(q)$ completes the proof.
\end{proof}

Let $\Pi(n)$ be the set of Motzkin left factors $\sigma=(s_1,\ldots, s_n)$ where each level step is decorated with either a $\mathbf{1}$ or $\mathbf{2}$. 
The \textit{monomial weight} of the $i$th step $s_i$ is $1$ if it is an up-step, $\theta^{(1)}_i\theta^{(2)}_i$ if it is a down-step, and $\theta^{(1)}_i$ (resp. $\theta^{(2)}_i$) if it is a level step decorated with $\mathbf{1}$ (resp. $\mathbf{2}$). 
The monomial weight of a path $\sigma$, $\wt_{\mathrm{m}}(\sigma)$, is the product of weights of each of its steps. 
Conversely, the path $\sigma$ is also determined by $\wt_{\mathrm{m}}(\sigma)$. 

Let $\Pi(n)_{>0}$ denote the set of paths $\sigma$ in $\Pi(n)$ that stay strictly above the $x$-axis except at $(0,0)$. 
\begin{proposition}\label{prop:wt_m-basis}
   The set $\{\wt_{\mathrm{m}}(\sigma):\sigma\in \Pi(n)_{>0}\}$ descends to a basis for $R^{(0,2)}_n$.
\end{proposition}
\begin{proof}
    For $j\ge 2$, define 
    \begin{equation}
        \theta'^{(2)}_j\coloneqq\theta^{(2)}_j+\sum_{2\le i\le n}\theta^{(2)}_i.
    \end{equation}
    Every path in $\Pi(n)_{>0}$ begins with an up-step; deleting this step creates a bijection from $\Pi(n)_{>0}$ to the set of decorated Motzkin left factors with $n-1$ steps, indexed by $2,\ldots,n$.
    Thus by \cite[Thm.~5.2]{KimRhoades2022}, applied to the variables $\{ \theta^{(1)}_2, \theta^{(2)}_2 ,\ldots, \theta^{(1)}_n, \theta^{(2)}_n\}$, the set
    \begin{equation}
        B=\{\wt_{\mathrm{m}}(\sigma):\sigma\in \Pi(n)_{>0}\}
    \end{equation}
    is a basis for $\wedge\{\theta^{(1)}_2,\ldots,\theta^{(1)}_n,\theta^{(2)}_2,\ldots,  \theta^{(2)}_n\}/\langle\theta^{(1)}_2\theta^{(2)}_2+\cdots+\theta^{(1)}_n\theta^{(2)}_n\rangle$. 
    Kim--Rhoades showed \cite[Eq.~(6.25)]{KimRhoades2022} that 
    \begin{equation}
        R^{(0,2)}_n\cong\wedge\{\theta^{(1)}_2,\ldots,\theta^{(1)}_n,\theta^{(2)}_2,\ldots,  \theta^{(2)}_n\}/\left\langle\theta^{(1)}_2\theta'^{(2)}_2+\cdots+\theta^{(1)}_n\theta'^{(2)}_n\right\rangle.
    \end{equation}

    It suffices to construct an algebra automorphism $\varphi$ of $\wedge\{\theta^{(1)}_2,\ldots,\theta^{(1)}_n,\theta^{(2)}_2,\ldots,  \theta^{(2)}_n\}$ that fixes the span of $B$ and sends 
    \begin{equation}\label{eq:primed-map}
    \theta^{(1)}_2\theta^{(2)}_2+\cdots+\theta^{(1)}_n\theta^{(2)}_n\mapsto \theta^{(1)}_2\theta'^{(2)}_2+\cdots+\theta^{(1)}_n\theta'^{(2)}_n.
    \end{equation}
    We desire $\varphi$ to be given by an upper triangular change of variables, that is,
    \begin{equation}
    \varphi(\theta^{(1)}_i)=\sum_{r=i}^n M_{ir}\theta^{(1)}_r \qquad \text{and} \qquad \varphi(\theta^{(2)}_i)=\sum_{r=i}^n N_{ir}\theta^{(2)}_r,
    \end{equation}
    where $M=(M_{ir})_{2\le i,r\le n}$ and $N=(N_{ir})_{2\le i,r\le n}$ are upper triangular matrices with nonzero diagonal entries, yet to be determined.  
    We claim that upper-triangularity automatically implies $\varphi(\Span B)=\Span B$. 

    Fix $\sigma\in \Pi(n)_{>0}$.
    Each monomial in the expansion of $\varphi(\wt_{\mathrm{m}}(\sigma))$ is obtained from $\wt_{\mathrm{m}}(\sigma)$ by replacing each variable $\theta^{(a)}_i$ with $\theta^{(a)}_r$ for some $r\ge i$.
    The height of a path after $m$ steps is $m$ minus the number of variables of index at most $m$ in its weight, so these replacements weakly increase at every height.
    Thus each nonzero monomial in the expansion is $\pm\wt_{\mathrm{m}}(\sigma')$ for some $\sigma' \in \Pi(n)_{>0}$, so $\varphi(\Span B)\subseteq \Span B$. 
    Since $\varphi$ is invertible, we obtain the equality $\varphi(\Span B) = \Span B$.
    
    It only remains to choose $M$ and $N$ so that equation~\eqref{eq:primed-map} holds.
    By comparing coefficients, this is equivalent to $M^{T}N=C$, where $C=(C_{ir})_{2\le i,r\le n}$ has $2$'s on the main diagonal and $1$'s everywhere else.
    As the leading principal minors of $C$ are $2,3,\ldots,n$, the matrix $C$ has an LU decomposition $C = LU$, and we take $M = L^{T}$ and $N = U$.
\end{proof}

\subsection{Antisymmetrizers and the Frobenius series}\label{subsec:antisym}
We will use a class of antisymmetrizers to extract the Frobenius series from the basis of Proposition~\ref{prop:wt_m-basis}.
Given any $\mu=(\mu_1,\ldots, \mu_\ell)\vdash n$, consider the associated parabolic subgroup 
\begin{equation}
    \symm_\mu\coloneqq\symm_{\mu_1}\times \symm_{\mu_2}\times\cdots\times\symm_{\mu_\ell}\subseteq \symm_n,
\end{equation}
where the first factor acts on the first $\mu_1$ elements of $\{1,2,\ldots, n\}$, the second factor acts on the next $\mu_2$ elements, and so on. 
Associated to this subgroup, there is a group algebra element
\begin{equation}
    \varepsilon_\mu\coloneqq\sum_{w\in \symm_\mu}\sgn(w)\cdot w
\end{equation}
which antisymmetrizes over $\symm_\mu$. 
Applying $\varepsilon_\mu$ to any $\symm_n$-module $M$ yields a vector space, whose dimension is given by the following standard lemma (see \cite[Lem.~2.2]{MuraiRhoadesWilson} for example).
\begin{lemma}\label{lem:e_mu}
    We have $\left\langle\Frob(M),e_\mu(\z)\right\rangle=\dim\varepsilon_\mu\cdot M.$
\end{lemma}

By Lemma~\ref{lem:e_mu}, 
$\langle\Frob(R^{(0,2)}_n),e_\mu(\z)\rangle = \dim \varepsilon_\mu\cdot R^{(0,2)}_n$, so it remains to derive a basis of $\varepsilon_\mu\cdot R^{(0,2)}_n$.
Fix a partition $\mu\vdash n$.  
Given any path $\sigma=(s_1,\ldots, s_n)\in \Pi(n)$, the \textit{$\mu_i$-segment of $\sigma$}  is defined to be the sequence of steps indexed by the numbers 
\begin{equation}
\mu_1+\cdots+\mu_{i-1}+1,\ldots, {\mu_1+\cdots+\mu_i}.
\end{equation} 
We say that $\sigma\in \Pi(n)$ is \textit{$\mu$-surviving} if for each $1\le i\le \ell(\mu)$, the $\mu_i$-segment of $\sigma$ is one of the following types:
\begin{enumerate}
    \item $U,\underbrace{{\mathbf{1}},\ldots,{\mathbf{1}}}_{a},\underbrace{{\mathbf{2}},\ldots,{\mathbf{2}}}_{b}$
    \item $\underbrace{{\mathbf{1}},\ldots,{\mathbf{1}}}_{a},\underbrace{{\mathbf{2}},\ldots,{\mathbf{2}}}_{b},D$
    \item $U,\underbrace{{\mathbf{1}},\ldots,{\mathbf{1}}}_{a},\underbrace{{\mathbf{2}},\ldots,{\mathbf{2}}}_{b},D$
    \item $\underbrace{{\mathbf{1}},\ldots,{\mathbf{1}}}_{a},\underbrace{{\mathbf{2}},\ldots,{\mathbf{2}}}_{b}$
\end{enumerate}
for $a,b$ nonnegative integers where $U$ (resp. $D$) denotes up-steps (resp. down-steps), and ${\mathbf{1}}$ and ${\mathbf{2}}$ denote level steps with the corresponding label. 
Let 
\begin{equation}
    \Pi^{\mu}(n)_{>0}\coloneqq\{\sigma\in \Pi(n)_{>0}:\text{$\sigma$ is $\mu$-surviving}\}.
\end{equation}

For a path $\sigma \in \Pi(n)$, let $(a(\sigma), b(\sigma))$ denote the bidegree of $\wt_{\mathrm{m}}(\sigma)$.
For a path $p \in P(n)$, let $\down(p)$ denote its number of down-steps.
For $m \geq 0$, consider the following complete homogeneous symmetric function $h_m(u,v) = u^m + u^{m-1}v + \cdots + v^m$, and set $h_{-1}(u,v) \coloneqq 0$.
\begin{lemma}\label{lem:surviving-gf}
Fix a partition $\mu \vdash n$ of length $\ell$. 
Then
    \begin{equation}
        \sum_{\sigma\in\Pi^\mu(n)_{>0}} u^{a(\sigma)}v^{b(\sigma)} = \prod_{i=1}^{\ell} h_{\mu_i-1}(u,v) \sum_{p\in P(\ell-1)} (uv)^{\down(p)}(u+v)^{\level(p)}.
    \end{equation}
\end{lemma}
\begin{proof}
    Consider a fixed $\sigma\in\Pi^\mu(n)_{>0}$. 
The $\mu_1$-segment of $\sigma$ has type (1), since $\sigma$ leaves the $x$-axis at its first step and never returns to it.
    For $2 \leq i \leq \ell$, replace the $\mu_i$-segment of $\sigma$ by an up-step if it has type (1), by a down-step if it has type (2), and by a level step if it has type (3) or (4).
    Then the resulting path is in $P(\ell-1)$. 
    Within a segment of any of the four types, the minimum height is attained at an endpoint.
    Thus every $p \in P(\ell-1)$ arises in this way, and the paths $\sigma$ mapping to $p$ are obtained by choosing a segment of type (1) with $\mu_1$ steps, and for each $i \geq 2$, a segment with $\mu_i$ steps of a type corresponding to the $(i-1)$-th step of $p$.

    It only remains to sum $u^{a} v^{b}$ over the segments with $m$ steps of each type.
    The segments of type (1) contribute $h_{m-1}(u,v)$, and those of type (2) contribute $uv h_{m-1}(u,v)$.
    Together, those of types (3) and (4) contribute $uv h_{m-2}(u,v)+h_m(u,v) = (u+v) h_{m-1}(u,v)$.
    Taking the product over the segments completes the proof.
\end{proof}

\begin{definition}[\cite{BergeronOPAC}]
    Given a partition $\mu$, let $\pi(\mu) \coloneqq \mu_1\mu_2\cdots\mu_{\ell(\mu)}$ denote the product of its parts, and define $\pi[\mu]_{q^2}\coloneqq[\mu_1]_{q^2}\cdots [\mu_{\ell(\mu)}]_{q^2}$. 
\end{definition}
Let $ f \ast g$ denote the Kronecker product of symmetric functions $f$ and $g$, defined by $\Frob(M) \ast \Frob(N) = \Frob(M \otimes N)$ for $\symm_n$-modules $M$ and $N$.
    Define the symmetric function
    \begin{equation}
        S_{n,d}\coloneqq\sum_{\substack{0 \leq i,j \leq n-1,\\i+j=n-d}}s_{(n-i,1^i)}\ast s_{(n-j,1^j)},
    \end{equation}
    so that \cite[Eq.~(6.7)]{KimRhoades2022} gives $\Frob(R^{(0,2)}_n) = S_{n,1} + S_{n,2}$.
We will need the following identity.
\begin{lemma}\label{lem:magic-identity}
Fix integers $n \geq 1$ and $d$. 
Then for any partition $\mu\vdash n$ of length $\ell$, 
\begin{equation}
\left\langle S_{n,d},e_{\mu}\right\rangle=\pi(\mu)\binom{2\ell-2}{\ell-d}.
\end{equation}
\end{lemma}

\begin{proof}
    We use induction on $\ell$, the base case of $\ell = 1$ being easy to verify. 
    For $\ell\ge 1$ consider $\mu\vdash n$ of length $\ell+1$, and suppose the last part of $\mu$ is $k>0$, and let $\rho\vdash n-k$ be the length $\ell$ partition obtained by removing this. 
    It is known \cite[Eq.~(3.14)]{IraciRhoadesRomero} that for $\lambda^{(1)},\lambda^{(2)}\vdash n$ 
    \begin{equation}\label{eq:ekperp-expansion}
        e_k^\perp (s_{\lambda^{(1)}}\ast s_{\lambda^{(2)}})=\sum_{\substack{\xi\vdash k\\ \nu^{(1)},\nu^{(2)}\vdash n-k}}c^{\lambda^{(1)}}_{\xi',\nu^{(1)}}\cdot c^{\lambda^{(2)}}_{\xi,\nu^{(2)}}\cdot (s_{\nu^{(1)}}\ast s_{\nu^{(2)}}),
    \end{equation}
    where $c^{\lambda}_{\xi,\nu}$ are the Littlewood--Richardson coefficients. 
    When $\lambda$ is a hook shape,  $c^\lambda_{\xi,\nu}$ is zero unless $\xi,\nu$ are hook shapes as well. 
    Thus we have 
    \begin{equation}\label{eq:ekperp-expansion-specific}
        e_k^\perp S_{n,d}=\sum_{i+j=n-d}\sum_{\substack{r<k\\a,b<n-k}}c^{(n-i,1^i)}_{(k-r,1^r),(n-k-a,1^a)}\cdot c^{(n-j,1^j)}_{(r+1,1^{k-r-1}),(n-k-b,1^b)}\cdot (s_{(n-k-a,1^a)}\ast s_{(n-k-b,1^b)}).
    \end{equation}
    Using the Littlewood--Richardson rule \cite{LittlewoodRichardson}, we see that 
    \begin{itemize}
        \item $c^{(n-i,1^i)}_{(k-r,1^r),(n-k-a,1^a)}$ is $1$ if $i\in \{a+r, a+r+1\}$, and 0 otherwise;
        \item $c^{(n-j,1^j)}_{(r+1,1^{k-r-1}),(n-k-b,1^b)}$ is $1$ if $j\in \{b+k-r-1,b+k-r\}$, and 0 otherwise.
    \end{itemize}
    
    Thus each $s_{(n-k-a,1^a)}\ast s_{(n-k-b,1^b)}$ appears in equation~\eqref{eq:ekperp-expansion-specific} with coefficient
    \begin{itemize}
        \item $2k$ if $a+b=n-k-d$; one for each of the tuples $(i,j)=(a+r,b+k-r)$ or $(i,j)=(a+r+1,b+k-r-1)$ and every $0\le r\le k-1$;
        \item $k$ if $a+b=n-k-d-1$; one for each of the tuples $(i,j)=(a+r+1,b+k-r)$ and every $0\le r\le k-1$;
        \item $k$ if $a+b=n-k-d+1$; one for each of the tuples $(i,j)=(a+r,b+k-r-1)$ and every $0\le r\le k-1$;
        \item $0$ otherwise.
    \end{itemize}
    Thus
    \begin{equation}
        e_k^\perp S_{n,d}=k\cdot \left(S_{n-k,d+1}+2S_{n-k,d}+S_{n-k,d-1}\right),
    \end{equation}
    and
    \begin{equation}
\begin{aligned}
    \left\langle S_{n,d},e_{\mu}\right\rangle  &=\left\langle e_k^\perp S_{n,d},e_\rho\right\rangle =k\left\langle S_{n-k,d+1},e_\rho\right\rangle+2k\left\langle S_{n-k,d},e_\rho\right\rangle+k\left\langle S_{n-k,d-1},e_\rho\right\rangle\\
    &=k\cdot \pi(\rho)\left[\binom{2\ell-2}{\ell-d-1}+2\binom{2\ell-2}{\ell-d}+\binom{2\ell-2}{\ell-d+1}\right] =\pi(\mu)\binom{2\ell}{\ell+1-d},
\end{aligned}
\end{equation}
completing the induction.
\end{proof}

\begin{lemma}\label{lem:antisym-basis}
    The set $B_\mu=\{\varepsilon_\mu\cdot\wt_{\mathrm{m}}(\sigma):\sigma\in \Pi^\mu(n)_{>0}\}$ descends to a basis for $\varepsilon_\mu\cdot R^{(0,2)}_n$.
\end{lemma}
 \begin{proof}
     By Proposition~\ref{prop:wt_m-basis}, the set of elements $\varepsilon_\mu\cdot \wt_{\mathrm{m}}(\sigma)$ for $\sigma\in \Pi(n)_{>0}$ spans $\varepsilon_\mu\cdot R^{(0,2)}_n$. 
     Suppose $\sigma$ has two up-steps in its $\mu_i$-segment, say at the $p$-th and $r$-th places. 
     Then the group algebra element $1-(p,r)$ is a factor of $\varepsilon_\mu$ that kills $\wt_{\mathrm{m}}(\sigma)$, which implies $\varepsilon_\mu\cdot\wt_{\mathrm{m}}(\sigma)=0$. 
     Thus we may discard any $\sigma$ with two or more up-steps in the same $\mu_i$-segment, and the resulting sub-collection of paths would still yield a spanning set for $\varepsilon_\mu\cdot R^{(0,2)}_n$. 
     Similar logic applies to those with two or more down-steps in the same $\mu_i$-segment.

Thus we may restrict our attention to those $\sigma$ whose $\mu_i$-segments each contain at most one up-step and at most one down-step. 
Note that for any $\sigma\in \Pi(n)_{>0}$, we can find $w\in\mathfrak S_\mu$ that rearranges the steps in its $\mu_i$-segment appropriately, such that each of the $\mu_i$-segments of $w\cdot\sigma\in\Pi(n)_{>0}$ is of one of the above four types. 
Since $\varepsilon_\mu\wt_{\mathrm{m}}(\sigma)=\pm\varepsilon_\mu\wt_{\mathrm{m}}(w\cdot\sigma)$, we can discard all $\sigma$'s whose segments are not of the above four types. 
Thus $B_\mu$ spans $\varepsilon_\mu\cdot R^{(0,2)}_n$. 

To show $B_\mu$ is indeed a basis, it suffices to show that $|\Pi^\mu(n)_{>0}| = \dim \varepsilon_\mu\cdot R^{(0,2)}_n$.
By decorating the level steps of the paths in $P(\ell(\mu)-1)$ and prepending an up-step to the beginning, we obtain the paths in $\Pi(\ell(\mu))_{>0}$.
Thus by Lemma~\ref{lem:surviving-gf} at $u=v=1$, Proposition~\ref{prop:wt_m-basis}, and \cite[Eq.~(6.8)]{KimRhoades2022},
\begin{equation}\label{eq:B_mu-count}
    |\Pi^\mu(n)_{>0}| = \pi(\mu) |\Pi(\ell(\mu))_{>0}| = \pi(\mu) \dim R^{(0,2)}_{\ell(\mu)} = \pi(\mu)\binom{2\ell(\mu)-1}{\ell(\mu)}.
    \end{equation}
Since $\Frob(R^{(0,2)}_n) = S_{n,1} + S_{n,2}$, by Lemma~\ref{lem:e_mu} and Lemma~\ref{lem:magic-identity},
\begin{equation}
    \dim \varepsilon_\mu\cdot R^{(0,2)}_n = \pi(\mu)\left[\binom{2\ell(\mu)-2}{\ell(\mu)-1}+\binom{2\ell(\mu)-2}{\ell(\mu)-2}\right] = \pi(\mu)\binom{2\ell(\mu)-1}{\ell(\mu)}.
\end{equation}
Finally comparing with equation~\eqref{eq:B_mu-count} completes the proof.
\end{proof}

\subsection{The \texorpdfstring{$q$}{q}-series}\label{subsec:q-series}
Now we can give an expression for the balanced $q$-series $\E^q_\pm(-2,0;n)$. 
\begin{theorem}\label{thm:q-Frob-Catalan}
    We have 
    \begin{equation}
    \E^q_\pm(-2,0;n)=(-q)^{1-n}\sum_{\mu\vdash n}\pi[\mu]_{q^2}C_{\ell(\mu)-1}(-q)f_\mu(\z).
    \end{equation}
\end{theorem}
\begin{proof}
    By Lemma~\ref{lem:e_mu} and Lemma~\ref{lem:antisym-basis}, for each $\mu \vdash n$, we have that
    \begin{equation}\label{eq:Hilb-q-deg}
        \left\langle\grFrob(R^{(0,2)}_n;\varnothing;u,v),e_\mu(\z)\right\rangle = \sum_{\sigma\in\Pi^\mu(n)_{>0}} u^{a(\sigma)}v^{b(\sigma)}.
    \end{equation}
    By Proposition~\ref{prop:balanced-q-reciprocity}, it suffices to show that the right-hand side equals $(-q)^{1-n}\pi[\mu]_{q^2}C_{\ell(\mu)-1}(-q)$ at the specialization $(u,v) = (-q,-q^{-1})$.
    At this specialization, we have the following simplifications: that $uv = 1$, that $u+v = -q-q^{-1}$, and that $h_{m-1}(u,v) = (-q)^{1-m}[m]_{q^2}$.
    Thus by Lemma~\ref{lem:surviving-gf}, the right-hand side of equation~\eqref{eq:Hilb-q-deg} becomes
    \begin{equation}
        (-q)^{\ell(\mu)-n}\pi[\mu]_{q^2}\sum_{p\in P(\ell(\mu)-1)}\wt_{-q}(p),
    \end{equation}
    and applying Lemma~\ref{lem:motzkin-weight-sum} completes the proof. 
\end{proof}

Theorem~\ref{thm:q-Frob-Catalan} establishes F.~Bergeron's conjecture \cite[Eq.~(2.16)]{BergeronOPAC}. 
To see this, we recall some notation from \cite{BergeronOPAC}: let $\E_n$ denote the ``variable-free'' symmetric function
\begin{equation}
    \E_n\coloneqq\sum_{\lambda,\mu}c_{\lambda\mu}s_{\lambda} \otimes s_\mu,
\end{equation}
where the sum is over the pairs $(\lambda,\mu)$ with $c_{\lambda\mu} \neq 0$.
Write $\E_n(\qq;\z)$ for the evaluation of the first tensor factor in the variables $\qq$ and of the second in $\z$. 
Write $\E_n[A;\z]$ for the plethystic evaluation of the first tensor factor at $A$.
By Theorem~\ref{thm:DSS}, we have that $\E_n(q_1,\ldots,q_k;\z) = \grFrob(R_n^{(k,0)};q_1,\ldots,q_k;\varnothing)$ for all $k \geq 0$, so
\begin{equation}
\begin{aligned}
    \E(k,0;n) &= \E_n(1^k;\z),\\
    \E^q(k,0;n) &= \E_n(1,q,\ldots,q^{k-1};\z),\\
    \E^q_\pm(k,0;n) &= \E_n(q^{1-k},q^{3-k},\ldots,q^{k-1};\z).
\end{aligned}
\end{equation}
Then as a consequence of the plethystic identity 
\begin{equation}
    s_\lambda[-q-1/q]=s_{\lambda'}(-q,-q^{-1})=\evalk{s_\lambda(q^{1-k},q^{3-k},\ldots, q^{k-1})}{-2},
\end{equation}
we have that 
\begin{equation}
    \E_n[-q-1/q;\mathbf{z}] = \E^q_\pm(-2,0;n)=\evalk{\grFrob(R_n^{(k,0)};q^{1-k},q^{3-k},\ldots, q^{k-1};\varnothing)}{-2}.
\end{equation} 
Thus Theorem~\ref{thm:q-Frob-Catalan} gives the following.
\begin{corollary}[{Conj. in \cite[Eq.~(2.16)]{BergeronOPAC}}]
    \begin{equation}
    (-q)^{n-1}\E_n[-q-1/q;\z]=\sum_{\mu\vdash n}\pi[\mu]_{q^2}C_{\ell(\mu)-1}(-q)f_\mu(\z),
    \end{equation}
    with $\pi[\mu]_{q^2}$ and $C_n(q)$ defined as before.
\end{corollary}
Since $C_n(-1)=\Cat_n$, setting $q=1$ in Theorem~\ref{thm:q-Frob-Catalan} gives the following.
\begin{corollary}[{Conj. in \cite[Eq.~(2.15)]{BergeronOPAC}}]\label{cor:-2 Frob}
    We have \begin{equation}\E(-2,0;n)=(-1)^{n-1}\sum_{\mu\vdash n}\pi(\mu)\Cat_{\ell(\mu)-1}f_\mu(\z).\end{equation}
\end{corollary}

We give an example, exhibiting the forgotten basis expansion.
\begin{example}
    Let $n=3$. By \cite[Thm.~6.1]{KimRhoades2022} (or by a direct computation),
    \begin{equation}
        \grFrob(R^{(0,2)}_3;\varnothing;u,v) = s_{(3)}(\z) + (u+v+uv)s_{(2,1)}(\z) + (u^2+uv+v^2)s_{(1,1,1)}(\z).
    \end{equation}
    Thus by Corollary~\ref{cor:E(k,j,n)}, we write
    \begin{equation}
        \E(-2,0;3) = s_{(3)}(\z) - s_{(2,1)}(\z) + 3s_{(1,1,1)}(\z) = 3f_{(3)}(\z) + 2f_{(2,1)}(\z) + 2f_{(1,1,1)}(\z).
    \end{equation}
Since $\pi(3)\Cat_{\ell(3)-1}=3$, $\pi(2,1)\Cat_{\ell(2,1)-1} = 2$, and $\pi(1,1,1)\Cat_{\ell(1,1,1)-1} = 2$, this agrees with Corollary~\ref{cor:-2 Frob}.
\end{example}

\begin{remark}
    We describe an alternative approach to Corollary~\ref{cor:-2 Frob}, which follows from Lemma~\ref{lem:surviving-gf} at $u=v=-1$ and an enumerative result of Josuat-Verg\`es--Rubey \cite{josuat2011crossings}.
    By \cite[Eq.~(19)]{josuat2011crossings}, the sum of $2^{\level(p)}$ over the paths $p \in P(m)$ ending at height $h$ is $\binom{2m}{m-h}-\binom{2m}{m-h-2}$.
    Since $\level(p) \equiv m-h \pmod 2$, the sum of $(-2)^{\level(p)}$ over $P(m)$ telescopes to $(-1)^m\big[\binom{2m}{m}-\binom{2m}{m-1}\big] = (-1)^m\Cat_m$.
    Since $h_{r-1}(-1,-1) = (-1)^{r-1}r$ for $r \geq 1$, the coefficient of $f_\mu(\z)$ in $\grFrob(R^{(0,2)}_n;\varnothing;-1,-1)$ is $(-1)^{n-1}\pi(\mu)\Cat_{\ell(\mu)-1}$.
\end{remark}
Finally, taking the Hall inner product with $h_{(1^n)}(\z)$ yields the corresponding result for the dimension, also conjectured in \cite[Section 2.5]{BergeronOPAC}.
\begin{corollary}\label{cor:Bergeron-dim}
For $n \geq 1$,
    \begin{equation}
    \evalk{\dim R_n^{(k,0)}}{-2}=(-1)^{n-1}\Cat_{n-1}.
    \end{equation}
\end{corollary}
\subsection{Extension to other types}
Using type-independent diagonal supersymmetry (Theorem~\ref{thm:DSS-W}), we can extend the results of Section~\ref{sec:main} to other types.
Let $W$ be a finite subgroup of $\GL(\C^n)$. 
Theorem~\ref{thm:general-q-reciprocity} has the following analogue, admitting a near-identical proof.
\begin{theorem}\label{thm:general-W}
    Fix a finite group $W \subseteq \GL(\C^n)$. 
    For nonnegative integers $k,j$,
    \begin{equation}
    \begin{aligned}
        &\evalkj{\grChar(R_W^{(k,j)};1,\ldots, q^{k-1};1,\ldots, q^{j-1})}{-k}{-j}\\
        &\qquad=\grChar\left(R_W^{(j,k)};-\tfrac{1}{q},\ldots, -\tfrac{1}{q^j};-\tfrac{1}{q},\ldots, -\tfrac{1}{q^k}\right).
    \end{aligned}
    \end{equation}
\end{theorem}
Since evaluating a character at the identity group element yields the corresponding dimension, we obtain the following type-independent analogue of Corollary~\ref{cor:Hilb}.
\begin{corollary}\label{cor:hilb-dim-W}
    For nonnegative integers $k,j$,
        \begin{equation}
    \begin{aligned}
        &\evalkj{\Hilb(R_W^{(k,j)};1,\ldots, q^{k-1};1,\ldots, q^{j-1})}{-k}{-j}\\
        &\qquad=\Hilb\left(R_W^{(j,k)};-\tfrac{1}{q},\ldots, -\tfrac{1}{q^j};-\tfrac{1}{q},\ldots, -\tfrac{1}{q^k}\right).
    \end{aligned}
    \end{equation}
    In particular, setting $q=1$ yields 
    \begin{equation}
    \evalkj{\dim R_W^{(k,j)}}{-k}{-j}=\sum_{d\ge 0}(-1)^d \dim \left(R_W^{(j,k)}\right)_d.
    \end{equation}
\end{corollary}
Corollary~\ref{cor:Bergeron-dim} extends to all irreducible real reflection groups. 
Note that the Catalan number which appears is always the type $A$ Catalan number.
\begin{theorem}\label{thm:type-independent}
    For any irreducible real reflection group $W$ of rank $n$ acting on its reflection representation $V = \C^n$, \begin{equation}\left.\dim R_W^{(k,0)}\right|_{k\mapsto -2}=(-1)^n\Cat_n.\end{equation}
\end{theorem}

\begin{proof}
    By Corollary~\ref{cor:hilb-dim-W} with $(k,j) = (2,0)$, the left side is $\Hilb(R_W^{(0,2)};\varnothing;-1,-1)$. 
    Since $W$ is real, $V \cong V^*$ and then by \cite[Thm.~4.2]{KimRhoades2022},
    \begin{equation}
        \Hilb(R_W^{(0,2)};\varnothing;u,v) = \sum_{0 \leq i+j \leq n} \left[ \binom{n}{i} \binom{n}{j} - \binom{n}{i-1} \binom{n}{j-1}\right]u^i v^j.
    \end{equation}
    At $u = v = -1$, by combining those terms with $i+j=d$, this becomes a telescoping sum, simplifying to $(-1)^n [ \binom{2n}{n} - \binom{2n}{n-1} ] = (-1)^n \Cat_{n}$.
\end{proof}

\subsection{Other negative evaluations}\label{subsec:negative-eval}
In this subsection, we record some more values for $\E(k,j;n)$ at negative $k,j$ using existing facts about coinvariant rings in the literature. 
Recall that
\begin{itemize}
    \item $\SYT(n)$ is the set of standard Young tableaux with $n$ cells,
    \item $\des(T)$ is the number of descents of $T$ ($i\in \{1,\ldots, n-1\}$ such that $i+1$ appears in a row below $i$ in $T$),
    \item $\maj(T)$ is the sum of descents of $T$, and
    \item $\shape(T)$ is the shape of $T$.
\end{itemize}

\subsubsection{\texorpdfstring{$\E(0,-1;n)$}{E(0,-1;n)}}
Stanley gave generating functions for the multiplicities of the irreducible characters in $R_n^{(1,0)}$. 
From \cite[proof of Prop.~4.9]{Stanley1979} and the fact that the number of permutations of $\mathfrak{S}_n$ of cycle type $\mu$ is $\frac{n!}{z_\mu}$, we obtain the following expression for the graded Frobenius series:
\begin{equation}\label{eq:1-0-ratio}
        \grFrob(R_n^{(1,0)}; q; \varnothing) = \sum_{\mu \vdash n} \frac{\prod_{i=1}^{n}(1 - q^i)}{\prod_{i}(1 - q^{\mu_i})} \cdot \frac{p_\mu(\z)}{z_\mu}.
    \end{equation}
By Corollary~\ref{cor:E(k,j,n)}, evaluating at $q=-1$ gives $\E(0,-1;n)$.
At $q=-1$, the numerator has a zero for each occurrence of $i$ even, that is, of order $\lfloor \frac{n}{2} \rfloor$. 
The denominator has a zero when $\mu_i$ is even, resulting in an order at most $\lfloor \frac{n}{2} \rfloor$. 
Thus the quotient is nonzero at $q=-1$ only if $\mu$ has exactly $\lfloor n/2 \rfloor$ even parts, that is, only if $\mu$ is $(2^{\lfloor \frac{n}{2} \rfloor}, 1^{n- 2\lfloor \frac{n}{2} \rfloor}) \eqqcolon \nu$.
One can check that  $2^{\lfloor n/2 \rfloor}\lfloor n/2 \rfloor! = z_\nu$ is exactly the coefficient of $p_\nu(\z)/z_\nu$ in equation~\eqref{eq:1-0-ratio} at $q=-1$, so we conclude the following.
\begin{proposition}
For $n \geq 1$, we have
    \begin{equation}
    \E(0,-1;n) = \begin{cases}
        p_{(2^{\frac{n}{2}})}(\z) &\text{ if $n$ even,}\\
        p_{(2^{\frac{n-1}{2}},1)}(\z) &\text{ if $n$ odd.}
    \end{cases}
\end{equation}
\end{proposition}

\subsubsection{\texorpdfstring{$\E(-1,-1;n)$}{E(-1,-1;n)}} 
Murai--Rhoades--Wilson \cite[Thm.~5.2]{MuraiRhoadesWilson} established the bigraded Frobenius series of $R_n^{(1,1)}$; in an equivalent form, it says
\begin{equation}
    \grFrob(R^{(1,1)}_n;q;u)=\sum_{T\in \SYT(n)}q^{\maj(T)}\prod_{1\le i\le \des(T)}\left(1+\frac{u}{q^i}\right)s_{\shape(T)}.
\end{equation}
Therefore
\begin{equation}
    \grFrob(R^{(1,1)}_n;-1;-1)=\sum_{T\in \SYT(n)}(-1)^{\maj(T)}\prod_{1\le i\le \des(T)}\left(1+(-1)^{i-1}\right)s_{\shape(T)}.
\end{equation}
The product on the right vanishes when $\des(T)\geq 2$. 
The tableau with zero descents is the only standard filling of row shape and contributes $s_{(n)}$. 
A tableau with one descent $i$ must have two-row shape $(n-a,a)$ where $1 \leq a \leq \min(i,n-i)$, and such a pair $(i,a)$ determines the tableau uniquely. This contributes $2(-1)^{\maj (T)}s_{\shape(T)}$.
Thus by Corollary~\ref{cor:E(k,j,n)}, we have the following.
\begin{proposition}
For $n \geq 1$, we have
 \begin{equation}
    \E(-1,-1;n)=\begin{cases}
        s_{(n)}(\z)&\text{ if $n$ odd,}\\
        s_{(n)}(\z) + 2\sum_{a=1}^{n/2} (-1)^as_{(n-a,a)}(\z)&\text{ if $n$ even.}
    \end{cases}
\end{equation}   
\end{proposition}

\subsubsection{\texorpdfstring{$\E(0,-2;n)$}{E(0,-2;n)}} Haiman proved a formula for the Frobenius character of $R^{(2,0)}_n$, along with the following $q$-specialization \cite[Prop.~3.12]{Haiman2002}:
\begin{equation}
    q^{\binom{n}2}\grFrob(R^{(2,0)}_n;q,q^{-1};\varnothing)=\sum_{\lambda\vdash n}\frac{s_{\lambda'}(1,q,\ldots, q^n)}{1+q+\cdots+q^n}s_\lambda(\z).
\end{equation}
Therefore by Proposition~\ref{prop:balanced-q-reciprocity} with $(k,j) = (0,2)$,
\begin{equation}
    \E^q_\pm(0,-2;n)=(-q)^{-\binom n2}\sum_{\lambda\vdash n}\frac{s_{\lambda'}(1,-q,\ldots, (-q)^n)}{1-q+\cdots+(-q)^n}s_\lambda(\z).
\end{equation}
In particular, letting $q\to 1$ yields
\begin{equation}
   \E(0,-2;n)=(-1)^{\binom n2}\sum_{\lambda\vdash n}k_\lambda s_\lambda(\z)
\end{equation}where \begin{equation}
    k_\lambda\coloneqq\lim_{q\to 1}\frac{s_{\lambda'}(1,-q,\ldots, (-q)^n)}{1-q+\cdots+(-q)^n},
\end{equation}
which can be given a product formula using the hook-content formula.

\section*{Acknowledgements}
We thank Matt Beck, François Bergeron, Brendon Rhoades, and Andrés Vindas-Meléndez for helpful conversations. 

\section*{AI methodology}
AI tools were used for computationally checking the main results and proofreading.

\bibliographystyle{plain}
\bibliography{biblio}
\end{document}